\documentclass[11pt]{amsart}
\usepackage[a4paper,hmargin=2.5cm,vmargin=2.4cm]{geometry}
\usepackage{mathtools,amsmath,amsthm,amssymb,amscd,amsfonts,tikz}
\usepackage{booktabs}
\usepackage{graphicx}
\usepackage[hidelinks,bookmarksnumbered,bookmarksdepth=1]{hyperref}
\hypersetup{pdftitle={A family of non-aspherical real toric spaces over nestohedra},pdfauthor={Younghan Yoon}}
\usetikzlibrary{arrows}

\theoremstyle{plain}
\newtheorem{theorem}{Theorem}[section]
\newtheorem{proposition}[theorem]{Proposition}
\newtheorem{lemma}[theorem]{Lemma}

\numberwithin{equation}{section}

\theoremstyle{definition}

\newtheorem{definition}[theorem]{Definition}

\newtheorem{example}[theorem]{Example}

\newtheorem{notation}[theorem]{Notation}

\newcommand{\cP}{\mathcal{P}}
\newcommand{\cQ}{\mathcal{Q}}

\newcommand{\cC}{\mathcal{C}}

\newcommand{\cF}{\mathcal{F}}

\newcommand{\cG}{\mathcal{G}}
\newcommand{\cZ}{\mathcal{Z}}

\newcommand{\cW}{\mathcal{W}}

\newcommand{\B}{\mathcal{B}}

\newcommand{\fS}{\mathfrak{S}}

\newcommand{\Q}{\mathbb{Q}}
\newcommand{\R}{\mathbb{R}}
\newcommand{\Z}{\mathbb{Z}}

\newcounter{condition}
\newcommand{\condlabel}[1]{%
  \begingroup
  \renewcommand{\thecondition}{#1}%
  \refstepcounter{condition}\label{cond:#1}%
  \textnormal{(#1)}%
  \endgroup}
\newcommand{\cond}[1]{\eqref{cond:#1}}
\newcommand{\RZ}{\R\cZ}
\newcommand{\tH}{\widetilde H}

\DeclareMathOperator{\Char}{char}

\DeclareMathOperator{\End}{End}

\DeclareMathOperator{\MF}{MF}

\DeclareMathOperator{\Lk}{Lk}

\DeclareMathOperator{\odd}{odd}
\DeclareMathOperator{\even}{even}
\DeclareMathOperator{\conv}{conv}

\DeclareMathOperator{\id}{id}
\DeclareMathOperator{\Alt}{Alt}
\DeclareMathOperator{\des}{des}

\makeatletter
\let\PaperSetTitle\@settitle
\def\@settitle{\global\topskip=16pt\relax\PaperSetTitle}
\makeatother
\begin{document}
\title[A family of non-aspherical real toric spaces over nestohedra]{A family of non-aspherical real toric spaces over nestohedra}

\author[]{Younghan Yoon}
\address{Research Institute of Basic Sciences, Ajou University, 206, World cup-ro, Yeongtong-gu, Suwon 16499, Republic of Korea}
\email{younghan300@ajou.ac.kr}

\date{December 15, 2026}


\thanks{This research was supported by Basic Science Research Program through the  National Research Foundation of Korea(NRF) funded by the Ministry of Education(RS-2021-NR060141)}

\begin{abstract}
Given a connected building set~$\B$ on~$V$, we define its~$q$-partial building set~$\B_q$ by retaining all singletons and all elements of cardinality at least~$q$.
For~$3\le q\le |V|$, the resulting nestohedron~$P_{\B_q}$ is non-flag, and hence the real toric spaces over~$P_{\B_q}$ are non-aspherical.

We show that their common universal cover is homotopy equivalent to a wedge of~$(q-1)$-spheres if and only if~$\B$ satisfies a certain deletion condition and the squarefree monomial ideal associated with its elements of cardinality~$q$ has a~$q$-linear resolution over every field.
In this case, the wedge consists of either a single sphere or a countably infinite collection of spheres.
We further show that, under these conditions, the first nonzero higher homotopy group~$\pi_{q-1}(Y)$ of every real toric space~$Y$ over~$P_{\B_q}$ is indecomposable as a~$\Z[\pi_1(Y)]$-module.
In fact, every endomorphism of this module is multiplication by an integer.

For the associated real toric manifold~$M$, we also determine when and by how much the Betti numbers of~$M$ and~$\pi_1(M)$ first differ over an arbitrary field.
Moreover, when~$\B$ is the graphical building set of a connected split graph, we give permutation formulas for the~$h$-vector of~$P_{\B_q}$ and the rational Betti numbers of~$M$.
\end{abstract}
\maketitle
\makeatletter
\begingroup
  \def\l@section{\@tocline{1}{2pt}{0pt}{2em}{}}
  \tableofcontents
\endgroup
\makeatother

\section{Introduction}\label{sec:introduction}
Let~$P$ be a simple polytope with facets~$F_1,\ldots,F_N$.
The \emph{real moment-angle manifold} associated with~$P$
is defined by~\cite{Davis-Januszkiewicz1991}
$$
\RZ_P=(P\times(\Z_2)^N)/{\sim},
$$
where~$(p,g)\sim(p',g')$ if and only if~$p=p'$
and~$g-g'\in\langle e_i\mid p\in F_i\rangle$,
with~$e_1,\ldots,e_N$ the standard basis of~$(\Z_2)^N$.
The natural~$(\Z_2)^N$-action on~$\RZ_P$ has orbit space~$P$.
The quotient by any freely acting subgroup is a
\emph{real toric space over~$P$}~\cite{Choi-Kaji-Theriault2017}.
All these spaces have a common universal cover,
since each is covered by~$\RZ_P$.

It is well known~\cite{Davis-Januszkiewicz-Scott1998,Uma2004,Davis-Kropholler2015}
that a real toric space over~$P$ is aspherical if and only if~$P$ is
\emph{flag}, that is, every collection of pairwise intersecting
facets of~$P$ has nonempty total intersection.
In particular, if~$P$ is flag, then the universal cover of each
real toric space~$Y$ over~$P$ is contractible and~$Y$ is a
classifying space for its fundamental group.
Consequently,
$$
H_i(Y;k)\cong H_i(\pi_1(Y);k)
$$
for every~$i\geq0$ and every field~$k$, with trivial coefficients.

Suppose now that~$P$ is non-flag, and let~$Y$ be a real toric space over~$P$.
We ask the following questions.
\begin{enumerate}
\item What is the homotopy type of the universal cover
of~$Y$?

\item How does~$\pi_1(Y)$ act on the first nonzero higher
homotopy group of~$Y$?

\item How does~$H_i(Y;k)$ compare with~$H_i(\pi_1(Y);k)$
for a field~$k$?
\end{enumerate}

We study these questions for a family of non-flag nestohedra obtained
by truncating a simplex in stages.
A \emph{building set}~$\B$ on a finite set~$V$ is a collection of
nonempty subsets of~$V$ containing all singletons and closed under
unions of intersecting sets. Its maximal elements are its
\emph{connected components}, and it is \emph{connected} if~$V\in\B$.
Building sets arose in the construction of wonderful models of
subspace arrangements~\cite{De_Concini-Procesi1995} and have been
studied more generally in finite
meet-semilattices~\cite{Feichtner-Kozlov2004,Feichtner-Yuzvinsky2004,Feichtner-Muller2005,Pagaria-Pezzoli2023,Eur-Ferroni-Matherne-Pagaria-Vecchi2026}.

For a building set~$\B$ on~$[n+1]=\{1,\ldots,n+1\}$, the associated
\emph{nestohedron}~$P_\B$ is the simple polytope given by the Minkowski sum of
coordinate simplices~\cite{Postnikov2009}
$$
P_{\B}
=
\sum_{I\in\B}\conv\{e_i:i\in I\},
$$
where~$e_i$ is the~$i$th coordinate vector in~$\R^{n+1}$.
Among the best-known examples are permutohedra, associahedra,
cyclohedra, and stellohedra, all of which are
flag~\cite{Postnikov-Reiner-Williams2008}.
The Hochschild polytopes of~\cite{Pilaud-Poliakova2025} also admit
realizations as nestohedra~\cite{Choi-Yoon2026}.
Nestohedra have been studied in polyhedral and enumerative
combinatorics~\cite{Postnikov2009,Postnikov-Reiner-Williams2008,Pilaud2017,Grujic2017},
tropical geometry~\cite{Feichtner-Sturmfels2005,Ardila-Reiner-Williams2006},
toric and symplectic
geometry~\cite{Dotsenko-Shadrin-Vallette2019,Suyama2020,Choi-Hwang2023},
and toric topology~\cite{Choi-Park2015,Limonchenko2017,Choi-Yoon2026,Choi-Yoon2025}.

Let~$\B$ be a connected building set on~$[n+1]$, where~$n\ge2$.
The nestohedron~$P_\B$ can be obtained from an~$n$-simplex
by truncating faces in order of nonincreasing
codimension~\cite{Feichtner-Yuzvinsky2004,Postnikov-Reiner-Williams2008}.
Grouping these truncations by codimension naturally leads
to a family of partial building sets in the sense
of~\cite{Bibby-Denham-Feichtner2022}.

Let~$\cQ_i$ denote the collection of all elements
of~$\B$ of cardinality~$i$.
For~$2\le q\le n+1$, we define the
\emph{$q$-partial building set} of~$\B$ by
$$
\B_q=\cQ_1\cup\bigcup_{i=q}^{n+1}\cQ_i.
$$
Thus~$P_{\B_{n+1}}$ is an~$n$-simplex and~$P_{\B_2}=P_\B$.
As~$q$ decreases from~$n$ to~$2$, we obtain~$P_{\B_q}$
from~$P_{\B_{q+1}}$ by truncating one face of
codimension~$q$ for each~$A\in\cQ_q$.
The nestohedron~$P_{\B_q}$ is non-flag whenever~$q\ge3$.

\subsection{Universal covers and higher homotopy groups}

Fix~$3\le q\le n+1$.
Over a field~$k$, the collection~$\cQ_q$ determines
the squarefree monomial ideal
$$
J_q(\B;k)=\Bigl(\prod_{i\in A}x_i\ \Bigm|\ A\in\cQ_q\Bigr)
\subseteq k[x_1,\ldots,x_{n+1}].
$$
We say that~$J_q(\B;k)$ has a~\emph{$q$-linear resolution}
if the free module in homological degree~$i$ of its minimal
graded free resolution is generated in degree~$q+i$
for every~$i\ge0$.

Consider the following two conditions on~$\B$.
\begin{itemize}
\item[\condlabel{D}] For every~$T\in\B$ with~$|T|>q$, there exists~$t\in T$
such that~$T\setminus\{t\}\in\B$.
\item[\condlabel{L}] The ideal~$J_q(\B;k)$ has a~$q$-linear resolution over every field~$k$.
\end{itemize}
Note that~\cond{D} implies~$\cQ_q\ne\varnothing$.

The following theorem addresses the first two questions.
\begin{theorem}\label{th:cover}
Let~$\B$ be a connected building set on~$[n+1]$ and~$Y$ a real toric space
over~$P_{\B_q}$, where~$3\le q\le n+1$.
\begin{enumerate}
\item\label{th:cover-1}
The universal cover~$\widetilde Y$ is homotopy equivalent
to a wedge of~$(q-1)$-spheres if and only if
both~\cond{D} and~\cond{L} hold.
In this case,
$$
\widetilde Y\simeq
\begin{cases}
S^{q-1},&|\cQ_q|=1,\\[2pt]
\displaystyle\bigvee_{i=1}^{\infty}S^{q-1},&|\cQ_q|\ge2.
\end{cases}
$$

\item\label{th:cover-2}
Assume~\cond{D} and~\cond{L}.
For every commutative ring~$R$ with identity, scalar multiplication
induces an isomorphism of rings
$$
R\cong
\End_{R[\pi_1(Y)]}
\bigl(\pi_{q-1}(Y)\otimes_{\Z}R\bigr).
$$
In particular,~$\pi_{q-1}(Y)$ is indecomposable as a~$\Z[\pi_1(Y)]$-module.
\end{enumerate}
\end{theorem}

The proof of Theorem~\ref{th:cover}~\eqref{th:cover-1}
in Section~\ref{subsec:cover-type} combines the homology
decomposition of the universal cover~\cite{Davis1987}
with the formula for the multigraded Betti numbers of
a squarefree monomial ideal~\cite{Hochster1977}.

In Section~\ref{sec:qp-action}, we show that under~\cond{D} and~\cond{L},
the universal cover~$\widetilde Y$ is the boundary of a
contractible~$(n+1)$-manifold.
We use this description together with Poincar\'e--Lefschetz duality
to prove Theorem~\ref{th:cover}~\eqref{th:cover-2}.

\subsection{Betti numbers and group homology}\label{subsec:intro-betti}

Among the real toric spaces over~$P_{\B_q}$, we consider
the \emph{real toric manifold}~$M=X_{\B_q}^{\R}$
canonically associated with~$P_{\B_q}$.
It is the real locus of the smooth projective toric
variety~$X_{\B_q}$ defined by the normal fan
of~$P_{\B_q}$~\cite{Davis-Januszkiewicz1991,Postnikov-Reiner-Williams2008}.

A \emph{missing face} of a simple polytope is an
inclusion-minimal collection of facets with empty intersection.
Let~$d$ be the smallest size of a missing face of~$P_{\B_q}$
consisting of at least three facets.

For a space or a group~$Z$ and a field~$k$,
write~$\beta_i(Z;k)=\dim_k H_i(Z;k)$.

\begin{theorem}\label{thm:main-bridge}
Let~$\B$ be a connected building set on~$[n+1]$
and suppose that~$3\le q\le n+1$.
Put~$\Gamma=\pi_1(M)$.
The first nonzero higher homotopy group of~$M$
is~$\pi_{d-1}(M)$.
\begin{enumerate}
\item\label{thm:main-bridge-1}
If~$\Char k=2$, the Betti numbers of~$M$
and~$\Gamma$ first differ in degree~$d$, with
$$
\beta_d(\Gamma;k)-\beta_d(M;k)=m_d,
$$
where~$m_d$ is the number of missing faces of~$P_{\B_q}$ of size~$d$.

\item\label{thm:main-bridge-2}
\enlargethispage*{3\baselineskip}
Suppose that~$\Char k\ne2$.
Then~$\beta_i(\Gamma;k)=0$ for all~$i>0$.
If every element of~$\B_q$ has odd cardinality,
then~$\beta_i(M;k)=0$ for all~$i>0$.
If~$\B_q$ contains an element of even cardinality,
let~$\ell$ be the least such cardinality.
Then the Betti numbers of~$M$ and~$\Gamma$
first differ in degree~$\ell-1$, with~$\beta_{\ell-1}(M;k)=|\cQ_\ell|$.
\end{enumerate}
\end{theorem}

Note that Theorem~\ref{thm:main-bridge} requires neither~\cond{D} nor~\cond{L}.

In Section~\ref{sec:qp-homology}, we prove Theorem~\ref{thm:main-bridge}
by comparing the Borel constructions associated with the nerve
of~$P_{\B_q}$ and its flagification.

\subsection{Permutation formulas for split graphs}

Theorem~\ref{thm:main-bridge} determines when and by how much the
Betti numbers of~$M$ and its fundamental group first differ.
It is natural to ask whether one can compute the Betti numbers
of~$M$ explicitly in every degree.

For a connected building set~$\B$, the entries of the~$h$-vector
of~$P_\B$ are the mod~$2$ Betti numbers
of~$X_\B^\R$~\cite{Davis-Januszkiewicz1991}.
When~$\B$ is chordal, the~$h$-vector of~$P_\B$ is given by the
descent distribution on~$\B$-permutations~\cite{Postnikov-Reiner-Williams2008},
and the rational Betti numbers of~$X_\B^\R$ are given in terms of
alternating permutations associated with restrictions
of~$\B$~\cite{Choi-Yoon2026}.

For a finite simple graph~$G$, the \emph{graphical building set}~$\B(G)$
consists of the nonempty vertex sets~$I$ for which the induced
subgraph~$G\vert_I$ is connected.
The associated nestohedron is the
\emph{graph associahedron}~\cite{Carr-Devadoss2006}.
Write~$\B_q(G)=(\B(G))_q$.
For connected~$G$, let~$M_q(G)$ denote the real toric
manifold~$X_{\B_q(G)}^\R$.

Let~$G$ be a connected \emph{split graph} with vertex
set~$[n+1]=C\sqcup D$, where~$C$ is a clique,~$D$ is
an independent set, and~$d<c$ for all~$d\in D$ and~$c\in C$.
With this labeling,~$\B=\B(G)$ is chordal.
However,~$\B_q$ is not chordal for~$3\le q\le n+1$,
since~$P_{\B_q}$ is non-flag and every chordal building set
gives a flag nestohedron~\cite{Postnikov-Reiner-Williams2008}.
We extend both permutation formulas to~$\B_q$
for~$2\le q\le n+1$.

We use the following notation.
\begin{itemize}
\item For~$I\subseteq[n+1]$, the restriction of~$\B$
to~$I$ is defined by~$\B\vert_I=\{A\in\B:A\subseteq I\}$.

\item A permutation~$w=w_1\cdots w_m$ of~$I$ is a
\emph{$\B\vert_I$-permutation} if, for each~$1\le i\le m$,
$w_i$ and~$\max\{w_1,\ldots,w_i\}$ lie in the same component
of~$\B\vert_{\{w_1,\ldots,w_i\}}$~\cite{Postnikov-Reiner-Williams2008}.
Write~$\fS(\B\vert_I)$ for the set of such permutations
and~$\des(w)$ for the number of descents of~$w$.

\item For~$w\in\fS(\B)$, consider the shortest prefix of~$w$
whose entries induce a subgraph of~$G$ with a connected
component of size at least~$q$.
Let~$I_q(w)$ be the vertex set of this component.
It is unique since every nonsingleton component meets~$C$.

\item Let~$\fS^{(q)}(\B)$ consist of the permutations~$w\in\fS(\B)$
for which the subword on~$I_q(w)=\{a_1<\cdots<a_s\}$ has the form
$$
(a_1,\ldots,a_{j-1},a_s,a_{s-1},\ldots,a_j)
\qquad\text{for some }1\le j\le s.
$$
\end{itemize}

\begin{theorem}\label{thm:main-toric}
Let~$G$ be a connected split graph on~$[n+1]$ with the labeling above
and suppose that~$2\le q\le n+1$. Then
$$
\sum_{i=0}^{n}h_i(P_{\B_q})t^i
=
\sum_{w\in\fS^{(q)}(\B)}t^{\des(w)}.
$$
\end{theorem}

Write~$\beta_i(M)=\beta_i(M;\Q)$.
Put~$r=\lceil q/2\rceil$.
For~$I\subseteq[n+1]$ with~$|I|=2m$ and~$m\ge r$,
let~$\Alt_r(\B\vert_I)$ consist of the~$\B\vert_I$-permutations~$w=w_1\cdots w_{2m}$
satisfying
$$
w_1>\cdots>w_{2r},\qquad
w_{2i}<w_{2i+1}>w_{2i+2}\quad\text{for all }r\le i<m.
$$

\begin{theorem}\label{thm:main-real}
Let~$G$ and~$q$ be as in Theorem~\ref{thm:main-toric}
and put~$r=\lceil q/2\rceil$.
For every~$i\ge1$,
$$
\beta_i(M_q(G))
=
\sum_{\substack{I\in\B_q\\|I|=2i-2r+2}}
\bigl|\Alt_r(\B\vert_I)\bigr|.
$$
\end{theorem}

When~$q=2$, we have~$\fS^{(2)}(\B)=\fS(\B)$, and~$\Alt_1(\B\vert_I)$
consists of the usual alternating~$\B\vert_I$-permutations
for each nonempty even subset~$I$.

In Section~\ref{sec:permutations}, we prove Theorem~\ref{thm:main-toric}
by constructing a descent-preserving bijection from the set
of~$\B_q$-trees to~$\fS^{(q)}(\B)$.
For Theorem~\ref{thm:main-real}, we use the poset of connected
vertex sets of even cardinality in each induced subgraph of~$G$.

\section{Preliminaries}\label{sec:preliminaries}

\subsection{Real toric spaces}
\label{subsec:toric}\label{subsec:qp-cubical}

For a simplicial complex~$K$ on~$S$ and~$\omega\subseteq S$, the
\emph{full subcomplex} of~$K$ on~$\omega$ is
$$
K\vert_\omega=\{\sigma\in K:\sigma\subseteq\omega\}.
$$

A \emph{missing face} of~$K$ is a set of vertices that does not belong
to~$K$ but whose proper subsets all belong to~$K$.
We write~$\MF_d(K)$ for the set of missing faces of cardinality~$d$.

Write~$2^\sigma$ for the simplex on~$\sigma$ and~$*$ for the
simplicial join. The \emph{link} of a face~$\sigma$ of~$K$ is
$$
\Lk_K(\sigma)=\{\tau\in K:\tau\cap\sigma=\varnothing,\,
\tau\cup\sigma\in K\}.
$$
For a vertex~$v$ of~$K$, put~$K-v=K\vert_{S\setminus\{v\}}$.
If~$\Lk_K(v)$ is a cone, we have~\cite{Barmakbook}
\begin{equation}\label{eq:Bar}
K\simeq K-v.
\end{equation}

For a simplicial complex~$K$ with vertex set~$S=[m]$, the associated
\emph{real moment-angle complex} is defined by~\cite{Choi-Kaji-Theriault2017}
$$
\RZ_K=\bigcup_{\sigma\in K}
\left\{(x_1,\ldots,x_m)\in(D^1)^m
\mid x_i\in S^0\text{ for }i\notin\sigma\right\},
$$
where~$D^1=[-1,1]$ and~$S^0=\{-1,1\}$.
Write~$\Z_2=\Z/2\Z$. The group~$(\Z_2)^S$ acts on~$\RZ_K$
by coordinatewise sign changes.
The \emph{nerve} of a simple polytope~$P$ is the simplicial complex
whose faces are the collections of facets with nonempty intersection.
When~$K$ is the nerve of~$P$, this construction gives the
real moment-angle manifold of Section~\ref{sec:introduction}
up to equivariant homeomorphism.

A \emph{characteristic map} on~$K$ is a map
$$
\lambda\colon S\longrightarrow(\Z_2)^r
$$
whose values span~$(\Z_2)^r$ and are linearly independent on each
face of~$K$. The \emph{characteristic matrix}~$\Lambda$ has
columns~$\lambda(a)$,~$a\in S$, and defines a linear map
from~$(\Z_2)^S$ to~$(\Z_2)^r$.
A subgroup~$H\le(\Z_2)^S$ acts freely on~$\RZ_K$ if and only if
it is the kernel of a characteristic matrix~\cite{Choi-Kaji-Theriault2017}.
The quotient~$\RZ_K/\ker\Lambda$ is a \emph{real toric space}.
If~$K$ is the nerve of a simple~$n$-polytope~$P$ and~$r=n$,
this quotient is a \emph{small cover} of~$P$.

Put~$H=\ker\Lambda$,~$Y=\RZ_K/H$ and~$\Gamma=\pi_1(Y)$.
Let~$U_K$ denote the universal cover of~$\RZ_K$ with the lifted cubical structure.

The \emph{flagification}~$K^f$ of~$K$ is the clique complex
of its~$1$-skeleton.
Since~$\RZ_K$ and~$\RZ_{K^f}$ have the same~$2$-skeleton,
we identify~$U_K$ with the inverse image of~$\RZ_K$ in~$U_{K^f}$.
Moreover,~$U_{K^f}$ is contractible~\cite{Davis2012,Davis2024}.

The \emph{right-angled Coxeter group} associated with~$K$ is
$$
W_K:=\left\langle \{s_a\}_{a\in S}\ \middle|\
s_a^2=1,\quad s_as_b=s_bs_a\ \text{for each edge }\{a,b\}\text{ of }K
\right\rangle.
$$
Since this presentation depends only on the~$1$-skeleton of~$K$,
we put~$W:=W_K=W_{K^f}$ and~$W':=[W,W]$.

The action of~$W$ on its \emph{Davis complex}~$U_{K^f}$ preserves~$U_K$.
By~\cite{Davis2008}, we have
\begin{equation}\label{eq:qp-deck}
\widetilde Y=U_K,\qquad
W'=\pi_1(\RZ_K)\le\Gamma\le W,
\end{equation}
where~$\Gamma$ is the inverse image of~$H$ under the abelianization
$W\to(\Z_2)^S$,~$s_a\mapsto e_a$.
We use the left action of~$\Gamma$ on~$U_K$ by deck transformations.

\begin{proposition}\label{prop:qp-cubical}
Suppose that~$K$ is non-flag and let~$d$ be the smallest size of
a missing face of~$K$ with at least three vertices.
Then the first nonzero higher homotopy group of~$Y$ is~$\pi_{d-1}(Y)$,
and there is a natural isomorphism of~$\Z[\Gamma]$-modules
$$
\pi_{d-1}(Y)\cong H_{d-1}(U_K;\Z).
$$
\end{proposition}

\begin{proof}
Every clique that is not a face of~$K$ contains a missing face
with at least three vertices. Thus every cube of~$\RZ_{K^f}$
outside~$\RZ_K$ has dimension at least~$d$.
Since~$U_K$ contains the~$(d-1)$-skeleton of the contractible
complex~$U_{K^f}$, cellular approximation shows that~$U_K$
is~$(d-2)$-connected.

For~$\tau\in\MF_d(K)$, the full subcomplex~$K\vert_\tau$
is the boundary of the simplex on~$\tau$.
Hence~$\RZ_{K\vert_\tau}$ is the boundary of a~$d$-cube and is
homeomorphic to~$S^{d-1}$. Since~$K\vert_\tau$ is a full subcomplex,
$\RZ_{K\vert_\tau}$ is a retract of~$\RZ_K$~\cite{Davis2012}.
Thus~$\pi_{d-1}(\RZ_K)\ne0$.
Since~$\RZ_K$ covers~$Y$ and~$d\ge3$,
we have~$\pi_{d-1}(Y)\ne0$.

The covering~$U_K\to Y$ and the Hurewicz theorem give the
isomorphism, which is~$\Gamma$-equivariant by naturality.
\end{proof}

\subsection{Nestohedra}\label{subsec:nestohedra}

Let~$\B$ be a building set on a finite set~$V$.
For~$I\subseteq V$, write~$\B\vert_I$ for its restriction to~$I$.

A subset~$N\subseteq\B\setminus\{V\}$ is a \emph{nested set}
if it satisfies the following conditions.
\begin{enumerate}
\item For any~$I,J\in N$, either~$I\subseteq J$,~$J\subseteq I$, or~$I\cap J=\varnothing$.
\item If~$I_1,\ldots,I_k\in N$ are pairwise disjoint and~$k\ge2$,
then~$I_1\cup\cdots\cup I_k\notin\B$.
\end{enumerate}
The nested sets form a simplicial complex~$K_\B$, called the
\emph{nested set complex} of~$\B$~\cite{Feichtner-Kozlov2004}.
For connected~$\B$ on~$V=[n+1]$, the nestohedron~$P_\B$ is a simple
$n$-polytope with facets indexed by~$\B\setminus\{V\}$.
Its nerve is~$K_\B$ and its normal fan is smooth~\cite{Feichtner-Sturmfels2005}.
When~$\B$ is disconnected, we follow~\cite{Choi-Yoon2026}
and retain its components as vertices of~$K_\B$.
Each such vertex is a cone point.
Two distinct elements of~$\B\setminus\{V\}$ are \emph{compatible}
if they form an edge of~$K_\B$.

For an even subset~$I\subseteq V$, let~$(K_\B)_I$ denote the full
subcomplex of~$K_\B$ on the vertices~$T$ for which~$|T\cap I|$ is odd.

For connected~$\B$ on~$V=[n+1]$, write~$X_\B$ for the smooth projective
toric variety defined by the normal fan of~$P_\B$ and~$X_\B^\R$ for its real locus.
Let~$e_1,\ldots,e_n$ be the standard basis of~$(\Z_2)^n$ and
put~$e_{n+1}=e_1+\cdots+e_n$.
Reducing the primitive facet normals modulo~$2$ gives
the characteristic map~\cite{Choi-Yoon2026,Postnikov2009}
$$
\lambda_\B\colon\B\setminus\{V\}\longrightarrow(\Z_2)^n,\qquad
I\longmapsto\sum_{i\in I}e_i.
$$
With~$\Lambda_\B$ the corresponding characteristic matrix, we have
$$
X_\B^\R\cong\RZ_{K_\B}/\ker\Lambda_\B
$$
as small covers of~$P_\B$~\cite{Davis-Januszkiewicz1991}.

\subsection{$q$-Partial building sets}\label{sec:partial}

Let~$\B$ be a building set on a finite set~$V$.

\begin{notation}
For~$1\le i\le |V|$ and~$A\subseteq V$, put
$$
\cQ_i=\{I\in\B:|I|=i\},
\qquad
\sigma_A=\{\{a\}:a\in A\}.
$$
In particular,~$\sigma_V=\cQ_1$.
\end{notation}

Recall that the~$q$-partial building set of~$\B$ is given by
$$
\B_q=\cQ_1\cup\bigcup_{i=q}^{|V|}\cQ_i
$$
for~$q\ge2$. In particular,~$\B_2=\B$.

Suppose that~$\B$ is connected and~$3\le q\le |V|$.
Since~$q\ge3$, the singleton vertices of~$K_{\B_q}$ are pairwise adjacent.
A collection~$\sigma_A$ of these vertices is nested if and only if
no nonsingleton of~$\B_q$ is contained in~$A$. Hence
\begin{equation}\label{eq:qp-delta}
K_{\B_q}\vert_{\cQ_1}
=\{\sigma_A\mid A\subseteq V,\ \B_q\vert_A=\sigma_A\}.
\end{equation}
Its missing faces are precisely the sets~$\sigma_A$ for which~$A$
is an inclusion-minimal nonsingleton of~$\B_q$.
Since~$V\in\B_q$, such an~$A$ exists and has cardinality at least~$q$.
Hence~$P_{\B_q}$ is non-flag.

Let~$k$ be a field.
For a simplicial complex~$K$ on a finite set~$S$, the
\emph{Stanley--Reisner ideal} of~$K$ over~$k$ is
$$
I_K=\Bigl(\prod_{a\in\tau}x_a\ \Bigm|\ \tau\subseteq S,\ \tau\notin K\Bigr)
\subseteq k[x_a:a\in S].
$$
Its minimal monomial generators correspond to the missing faces of~$K$.

\begin{definition}
A homogeneous ideal in a standard graded polynomial ring over~$k$
has a~\emph{$q$-linear resolution} if the free module in homological
degree~$i$ of its minimal graded free resolution is generated
in degree~$q+i$ for every~$i\ge0$.
\end{definition}

It follows from~\cite{Hochster1977} that a nonzero Stanley--Reisner
ideal~$I_K$ has a~$q$-linear resolution over~$k$ if and only if
\begin{equation}\label{eq:qp-hochster}
\tH_i(K\vert_\tau;k)=0
\qquad\text{for all }\varnothing\ne\tau\subseteq S
\text{ and }i\ne q-2.
\end{equation}

The following is a consequence of~\cite{Bigdeli-Herzog-Zaare-Nahandi2018}.

\begin{proposition}\label{prop:exchange}
Suppose that~$J_q(\B;k)$ has a~$q$-linear resolution over a field~$k$.
For any~$A,T\in\cQ_q$, there exists a sequence
$$
A=A_0,\ldots,A_t=T
$$
of elements of~$\cQ_q$ contained in~$A\cup T$
such that~$|A_{i-1}\cap A_i|=q-1$ for every~$1\le i\le t$.
\end{proposition}

\section{Universal covers and higher homotopy groups}\label{sec:int-universal}

Fix a connected building set~$\B$ on~$V=[n+1]$ and an integer~$q$
with~$3\le q\le n+1$.
Put~$K:=K_{\B_q}$,~$S:=\B_q\setminus\{V\}$ and~$W:=W_K$.

We say that~$\B_q$ satisfies~\condlabel{C} if, for any two
nonsingletons~$A,T\in\B_q$,
$$
T\nsubseteq A
\quad\Longrightarrow\quad
A\cup\{x\}\in\B_q
\quad\text{for some }x\in T\setminus A.
$$

\subsection{The homotopy type of the universal cover}\label{subsec:cover-type}

We first record a consequence of Proposition~\ref{prop:exchange}
that does not require~\cond{D}. Suppose that~$J_q(\B;k)$ has
a~$q$-linear resolution over a field~$k$. If~$A\in\B_q$ contains~$P\in\cQ_q$
and~$Q\in\cQ_q$ is not contained in~$A$, then~$A\cup\{x\}\in\B_q$ for some~$x\in
Q\setminus A$.
Indeed, in a sequence of exchanges from~$P$ to~$Q$ within~$P\cup Q$,
let~$P_i$ be the first set not contained in~$A$. Then~$P_i\setminus A=\{x\}$
and~$|P_i\cap A|=q-1$.
The building set axiom gives~$A\cup\{x\}=A\cup P_i\in\B_q$.

\begin{lemma}\label{lem:enlarge}
Suppose that~$\B$ satisfies~\cond{D} and that~$J_q(\B;k)$ has
a~$q$-linear resolution over some field~$k$.
Then~$\B_q$ satisfies~\cond{C}.
\end{lemma}

\begin{proof}
Let~$A,T\in\B_q$ be nonsingletons with~$T\nsubseteq A$.
By~\cond{D},~$A$ contains an element of~$\cQ_q$, and successive
deletions from~$T$ give sets~$T_i\in\B_q$ of size~$i$ with~$T_{|T|}=T$
and~$T_{i-1}\subset T_i$ for~$q<i\le |T|$.
If~$T_q\nsubseteq A$, the exchange argument with~$Q=T_q$ gives
$A\cup\{x\}\in\B_q$ for some~$x\in T_q\setminus A$.
Otherwise, choose the least~$i$ with~$T_i\nsubseteq A$.
Then~$T_i\setminus A=\{x\}$ for some~$x\in T\setminus A$.
Since~$T_{i-1}\subseteq A\cap T_i$, we have~$A\cup\{x\}=A\cup T_i\in\B_q$.
\end{proof}

\begin{samepage}
Recall that~$\sigma_T=\{\{i\}:i\in T\}$ for~$T\subseteq V$.

\begin{proposition}\label{lem:qp-first}
Suppose that~$\B_q$ satisfies~\cond{C}.
\begin{enumerate}
\item\label{lem:qp-first-1}
Let~$\tau\in K^f$. Every missing face of~$K\vert_\tau$ consists
of singleton vertices.

\item\label{lem:qp-first-2}
If, in addition,~$\B$ satisfies~\cond{D}, then the missing faces
of~$K$ of size at least three are precisely the sets~$\sigma_T$
with~$T\in\cQ_q$.
\end{enumerate}
\end{proposition}
\end{samepage}

\begin{proof}
\eqref{lem:qp-first-1} Let~$\tau\in K^f$.
Since~$\tau$ is a clique, any two incomparable elements of~$\tau$
are disjoint.
Suppose that a collection of at least two pairwise disjoint
elements of~$\tau$ has union~$U\in\B_q$ and contains a
nonsingleton~$B$.
By~\cond{C}, some~$x\in U\setminus B$ satisfies~$B\cup\{x\}\in\B_q$.
Let~$B'$ be the unique element of this disjoint collection containing~$x$.
Then~$B\cup B'=(B\cup\{x\})\cup B'\in\B_q$, contrary to the
compatibility of~$B$ and~$B'$.

Thus a subcollection of~$\tau$ is nested if and only if its
singleton vertices form a nested set.
In particular, every missing face of~$K\vert_\tau$ consists of
singleton vertices.

\eqref{lem:qp-first-2} Let~$\tau$ be a missing face of~$K$ of size at least three.
Every pair of vertices of~$\tau$ is an edge, and then~$\tau\in K^f$.
Since~$\tau$ is itself a missing face of~$K\vert_\tau$,
\eqref{lem:qp-first-1} shows that it consists of singleton vertices.
Conversely, every missing face of~$K\vert_{\cQ_1}$ is a missing face
of~$K$ of size at least~$q$.
By~\eqref{eq:qp-delta}, these faces are the sets~$\sigma_T$ for
inclusion-minimal nonsingletons~$T$ of~$\B_q$.
By~\cond{D}, these~$T$ are precisely the elements of~$\cQ_q$.
\end{proof}

For~$w\in W$, let~$\ell(w)$ be the length of a shortest
expression for~$w$ in the generators~$s_a$,~$a\in S$.
The \emph{right descent set} of~$w$ is defined by
$$
D(w):=\{a\in S\mid\ell(ws_a)<\ell(w)\}.
$$
The sets~$D(w)$ are precisely the faces of~$K^f$~\cite{Davis2008}.
Since~$W$ is right-angled, a face~$\tau\in K^f$ occurs as~$D(w)$
for infinitely many~$w$ if~$s_as_b\ne s_bs_a$ for some~$a\in\tau$
and~$b\in S$.

For~$\varnothing\ne\tau\subseteq S$, the union of the facets
of~$P_{\B_q}$ indexed by~$\tau$ has the same homology
as~$K\vert_\tau$~\cite{Davis2008}.
Applying the homology decomposition of~\cite{Davis1987}
to the universal cover described in~\cite{Davis-Januszkiewicz-Scott1998},
we obtain, for any commutative ring~$R$ and~$i>0$,
\begin{equation}\label{eq:int-chain}
H_i(U_K;R)\cong
\bigoplus_{w\in W\setminus\{1\}}
\tH_{i-1}(K\vert_{D(w)};R).
\end{equation}

If~$\B_q$ satisfies~\cond{C},
Proposition~\ref{lem:qp-first}~\eqref{lem:qp-first-1}
implies that~$K\vert_{D(w)}$ is a cone whenever~$D(w)$
contains a nonsingleton.
Hence only the summands with~$D(w)=\sigma_A$ for some
$\varnothing\ne A\subseteq V$ can contribute to~\eqref{eq:int-chain}.

Let~$k$ be a field.
By~\eqref{eq:qp-delta}, the ideal~$I_{K\vert_{\cQ_1}}$ is nonzero.
It follows from~\eqref{eq:qp-hochster} that this ideal has
a~$q$-linear resolution over~$k$ if and only if
\begin{equation}\label{eq:int-field}
\tH_i(K\vert_{\sigma_A};k)=0
\qquad\text{for all }\varnothing\ne A\subseteq V
\text{ and }i\ne q-2.
\end{equation}
If~$\B$ satisfies~\cond{D}, then the inclusion-minimal
nonsingletons of~$\B_q$ are precisely the elements of~$\cQ_q$.
Hence~$I_{K\vert_{\cQ_1}}=J_q(\B;k)$.

\begin{lemma}\label{lem:qp-field}
Let~$k$ be a field. Then~$\tH_i(U_K;k)=0$ for all~$i\ne q-1$
if and only if~\cond{D} holds and~$J_q(\B;k)$ has a~$q$-linear
resolution over~$k$.
\end{lemma}

\begin{proof}
Suppose first that~\cond{D} holds and~$J_q(\B;k)$ has a~$q$-linear
resolution over~$k$.
The equality~$I_{K\vert_{\cQ_1}}=J_q(\B;k)$ gives~\eqref{eq:int-field}.
By Lemma~\ref{lem:enlarge},~$\B_q$ satisfies~\cond{C}.
Hence only the summands with~$D(w)=\sigma_A$ can contribute
to~\eqref{eq:int-chain}, and these vanish for~$i\ne q-1$
by~\eqref{eq:int-field}.
Also,~$\tH_0(U_K;k)=0$ since~$U_K$ is connected.

Conversely, suppose that~$\tH_i(U_K;k)=0$ for all~$i\ne q-1$.
Since every nonempty~$\sigma_A$ occurs as a descent set,
\eqref{eq:int-chain} implies~\eqref{eq:int-field}.
Hence~$I_{K\vert_{\cQ_1}}$ has a~$q$-linear resolution.
All its minimal monomial generators have degree~$q$. Thus every
nonsingleton of~$\B_q$ contains an element of~$\cQ_q$,
and~$J_q(\B;k)=I_{K\vert_{\cQ_1}}$ has a~$q$-linear resolution.

It remains to prove~\cond{D}.
Suppose that~\cond{D} fails for some~$T\in\B_q$ with~$|T|>q$.
Take~$P\in\cQ_q$ with~$P\subseteq T$ and choose~$B\in\B_q$
maximal subject to~$P\subseteq B\subsetneq T$.
Put~$A=T\setminus B$ and~$s=|A|$. Since~$T\setminus\{t\}\notin\B$
for every~$t\in T$, we have~$s\ge2$.

Every~$Q\in\cQ_q$ contained in~$T$ lies in~$B$. Otherwise, the
observation preceding Lemma~\ref{lem:enlarge}, applied to~$B$,~$P$
and~$Q$, gives~$B\cup\{x\}\in\B_q$ for some~$x\in Q\setminus B$.
Since~$s\ge2$, this is a proper subset of~$T$, contrary to maximality.

Now put~$\tau=\sigma_{P\cup A}\cup\{B\}$.
Among the singletons of~$\tau$, the only missing face is~$\sigma_P$,
since every element of~$\cQ_q$ contained in~$P\cup A$ is contained
in~$(P\cup A)\cap B=P$.
A missing face of~$K\vert_\tau$ containing~$B$ can involve only
singletons in~$\sigma_A$, since each singleton in~$\sigma_P$
is contained in~$B$.
Since~$B\cup A=T\in\B_q$ and~$B\cup A'\notin\B_q$ for
every~$\varnothing\ne A'\subsetneq A$ by the maximality of~$B$,
the only such missing face is~$\sigma_A\cup\{B\}$.
Both missing faces have at least three vertices. Hence~$\tau$ is
a clique and
$$
K\vert_\tau=\partial(2^{\sigma_P})*\partial(2^{\sigma_A\cup\{B\}})
\cong S^{q+s-2}.
$$
Since~$\tau$ occurs as a descent set,~\eqref{eq:int-chain}
gives~$H_{q+s-1}(U_K;k)\ne0$, a contradiction.
\end{proof}

\begin{lemma}\label{lem:integral-homology}
Suppose that~$\B$ satisfies~\cond{D} and~\cond{L}.
Then~$\tH_i(U_K;\Z)=0$ for~$i\ne q-1$ and
$$
H_{q-1}(U_K;\Z)\cong
\begin{cases}
\Z,&|\cQ_q|=1,\\[2pt]
\displaystyle\bigoplus_{i=1}^{\infty}\Z,&|\cQ_q|\ge2.
\end{cases}
$$
\end{lemma}

\begin{proof}
By Lemma~\ref{lem:qp-field},~$\tH_i(U_K;k)=0$ for~$i\ne q-1$
over every field~$k$.
Since each~$K\vert_{D(w)}$ is finite,~\eqref{eq:int-chain} expresses
each~$H_i(U_K;\Z)$ with~$i>0$ as a direct sum of finitely generated
abelian groups.
If any summand had~$p$-torsion for some prime~$p$, the universal
coefficient theorem would give nonzero homology over~$\Z_p$ in
two consecutive positive degrees, contradicting Lemma~\ref{lem:qp-field}.
Hence all summands are free abelian, and taking~$k=\Q$ gives
the asserted vanishing.

Suppose first that~$\cQ_q=\{P\}$. By~\cond{D}, every nonsingleton
of~$\B_q$ contains~$P$. Thus each vertex of~$\sigma_P$ is adjacent
to every other vertex of~$K$. By Lemma~\ref{lem:enlarge} and
Proposition~\ref{lem:qp-first}~\eqref{lem:qp-first-2}, the only missing face of size at least
three is~$\sigma_P$. Hence~$L=K\vert_{S\setminus\sigma_P}$ is flag and
$$
K=\partial(2^{\sigma_P})*L,\qquad
\RZ_K\cong S^{q-1}\times\RZ_L.
$$
The universal cover of~$\RZ_L$ is contractible, including the
case~$L=\{\varnothing\}$ when~$\RZ_L$ is a point.
It follows that~$U_K\simeq S^{q-1}$.

Suppose now that~$|\cQ_q|\ge2$ and choose distinct~$P,Q\in\cQ_q$.
By Lemma~\ref{lem:enlarge},~$\B_q$ satisfies~\cond{C}.
Since~$P\nsubseteq Q$, there is some~$v\in P\setminus Q$
with~$Q\cup\{v\}\in\B_q$.
The vertices~$\{v\}$ and~$Q$ are not adjacent in~$K$.
Hence~$s_{\{v\}}$ and~$s_Q$ do not commute.
Since~$\{v\}\in\sigma_P$ and~$\sigma_P\in K^f$, there are infinitely
many~$w\in W$ with~$D(w)=\sigma_P$.
As~$K\vert_{\sigma_P}=\partial(2^{\sigma_P})$,
each such~$w$ contributes a copy of~$\Z$ to~\eqref{eq:int-chain}
in degree~$q-1$.
Thus~$H_{q-1}(U_K;\Z)$ has countably infinite rank,
since~$W$ is countable and each~$K\vert_{D(w)}$ is finite.
\end{proof}

We recall the uniqueness of Moore spaces~\cite{Hatcher2002}.
For~$r\ge2$, two simply connected CW complexes whose reduced integral
homology is concentrated in degree~$r$ are homotopy equivalent
if their homology groups in degree~$r$ are isomorphic.

\begin{proof}[Proof of Theorem~\ref{th:cover}~\eqref{th:cover-1}]
By~\eqref{eq:qp-deck}, the universal cover of~$Y$ is~$U_K$.
If~$U_K$ is homotopy equivalent to a wedge of~$(q-1)$-spheres,
Lemma~\ref{lem:qp-field} applied over every field gives
both~\cond{D} and~\cond{L}.

Conversely, assume~\cond{D} and~\cond{L}.
By Lemma~\ref{lem:integral-homology},~$U_K$ and the wedge of spheres
in the statement have isomorphic reduced integral homology concentrated
in degree~$q-1$. Both are simply connected CW complexes and~$q-1\ge2$.
Hence they are homotopy equivalent by the uniqueness of Moore spaces.
\end{proof}

\subsection{The action of the fundamental group}\label{sec:qp-action}

Let~$R$ be a commutative ring with identity.
For a real toric space~$Y$ over~$P_{\B_q}$, write
$$
\Gamma:=\pi_1(Y),\qquad \Pi_R:=\pi_{q-1}(Y)\otimes_{\Z}R.
$$
By~\eqref{eq:qp-deck},~$U_K$ is the universal cover of~$Y$
and~$W'=\pi_1(\RZ_K)\le\Gamma$.
Every~$R[\Gamma]$-endomorphism of~$\Pi_R$ is also
an~$R[W']$-endomorphism. We first study the action of~$W'$ because
it acts freely on the entire Davis complex~$U_{K^f}$, with compact
quotient~$\RZ_{K^f}$.

To determine the boundary of~$U_{K^f}$, we realize~$K^f$ and~$K$
as the deletion and the link of the same vertex in a simplicial sphere.
Let~$\cC$ be a connected building set on~$E$ and let~$A\in\cC\setminus\{E\}$.
Put
$$
\cC/A=\{\varnothing\ne T\subseteq E\setminus A\mid
T\in\cC\text{ or }T\cup A\in\cC\}.
$$
By~\cite{Zelevinsky2006}, we have
\begin{equation}\label{eq:nested-link}
\Lk_{K_\cC}(A)\cong K_{\cC\vert_A}*K_{\cC/A}.
\end{equation}
A vertex~$T$ of~$\Lk_{K_\cC}(A)$ maps to~$T$ in~$K_{\cC\vert_A}$
if~$T\subsetneq A$, and to~$T\setminus A$ in~$K_{\cC/A}$ otherwise.

Suppose that~$\B_q$ satisfies~\cond{C} and~$\B$ satisfies~\cond{D}.
Adjoin a new element~$0$ to~$V$ and put
$$
\B^+=\{\{i\}:i\in V\cup\{0\}\}
\cup\{T\cup\{0\}:T\in\B_q,\ |T|\ge q\}.
$$
The union of any two nonsingletons~$A,T\in\B_q$ belongs to~$\B_q$.
Indeed, if~$T\nsubseteq A$, then~\cond{C} gives~$x\in T\setminus A$
with~$A\cup\{x\}\in\B_q$. Since this set meets~$T$, the building set
axiom gives~$A\cup T\in\B_q$. Thus~$\B^+$ is a connected building set.

Every nonsingleton of~$\B^+$ has size at least~$q+1$.
Thus~$(\B^+)_{q+1}=\B^+$.
Moreover,~$\B^+$ satisfies~\cond{C} and~\cond{D} with~$q$ replaced
by~$q+1$, since we can adjoin or delete the same element of~$V$
as in~$\B_q$ while keeping~$0$.

Put~$L=K_{\B^+}$ and~$v=\{0\}$. Since~$\B^+/v=\B_q$
and~$K_{\B^+\vert_v}=\{\varnothing\}$,~\eqref{eq:nested-link}
identifies~$\Lk_L(v)$ with~$K$ via~$A\mapsto A\setminus\{0\}$.

Proposition~\ref{lem:qp-first}~\eqref{lem:qp-first-2} applied
to~$\B^+$ shows that the missing faces of~$L$ of size at least three
are precisely~$\{v\}\cup\sigma_T$ with~$T\in\cQ_q$.
Hence~$L-v$ is flag. Also,~$v$ is adjacent to every other vertex,
since it is contained in every nonsingleton and~$\B^+$ has no
element of size two. As~$q+1\ge4$,~$L$ has no missing face of size three.
We obtain that every edge of~$L-v$ belongs to~$\Lk_L(v)$.
Then~$L-v$ and~$\Lk_L(v)$ have the same~$1$-skeleton.
Since~$L-v$ is flag, the vertex map~$A\mapsto A\setminus\{0\}$
induces the simplicial isomorphisms
\begin{equation}\label{eq:ball-link}
L-v\cong K^f,\qquad \Lk_L(v)\cong K.
\end{equation}

Deleting a vertex from a polytopal~$n$-sphere gives a triangulated
$n$-ball whose boundary is the link of the deleted vertex~\cite{Bagchi-Datta2008}.

\begin{lemma}\label{lem:int-ball}
If~$\B$ satisfies~\cond{D} and~\cond{L}, then the Davis complex~$U_{K^f}$ is an~$(n+1)$-manifold with boundary~$U_K$.
\end{lemma}

\begin{proof}
By Lemma~\ref{lem:enlarge},~$\B_q$ satisfies~\cond{C}.
Since~$\B^+$ is a connected building set on~$n+2$ elements,
$L=K_{\B^+}$ is a polytopal~$n$-sphere.
Hence~$L-v$ is an~$n$-ball with boundary~$\Lk_L(v)$.
By~\eqref{eq:ball-link},~$K^f$ is therefore an~$n$-ball
with boundary~$K$.

At each vertex~$w$ of~$U_{K^f}$, the varying coordinates of the
cubes through~$w$ identify the link of~$w$ in~$U_{K^f}$ with~$K^f$
and its link in~$U_K$ with~$K$.
Taking open cones gives a homeomorphism from the open star of~$w$
in~$U_{K^f}$ to~$\R^n\times[0,\infty)$ that maps the intersection
of this star with~$U_K$ onto~$\R^n\times\{0\}$.
These open stars cover~$U_{K^f}$, and then~$\partial U_{K^f}=U_K$.
\end{proof}

Let~$N$ be a compact connected orientable~$m$-manifold
with nonempty boundary.
Let~$\widetilde N$ denote its universal cover.
By Poincar\'e--Lefschetz duality~\cite{Bieri1981,Friedl-Nagel-Orson-Powell2025},
$$
H^i(N;R[\pi_1(N)])
\cong H_{m-i}(N,\partial N;R[\pi_1(N)])
\cong H_{m-i}(\widetilde N,\partial\widetilde N;R).
$$
Suppose that~$\widetilde N$ is contractible.
Then~$N$ is a classifying space for~$\pi_1(N)$,
and we have an isomorphism of right~$R[\pi_1(N)]$-modules
\begin{equation}\label{eq:pl-cover}
H^i(\pi_1(N);R[\pi_1(N)])
\cong\tH_{m-i-1}(\partial\widetilde N;R).
\end{equation}

Let~$G$ be a group admitting a finite classifying space.
Suppose that~$R\ne0$,~$H^i(G;R[G])=0$ for~$i\ne r$,
and~$H^r(G;R[G])$ is free of positive rank over~$R$.
It follows from~\cite{Bieri1981} that scalar multiplication
induces an isomorphism of rings
\begin{equation}\label{eq:scalar-end}
R\cong\End_{R[G]}\bigl(H^r(G;R[G])\bigr).
\end{equation}

\begin{proof}[Proof of Theorem~\ref{th:cover}~\eqref{th:cover-2}]
Assume~\cond{D} and~\cond{L}. Put~$m=n+1$ and let~$N=\RZ_{K^f}$.
By Lemma~\ref{lem:int-ball}, the quotient~$N=U_{K^f}/W'$ is a
compact connected~$m$-manifold with
$$
\partial N=\RZ_K,\qquad
(\widetilde N,\partial\widetilde N)=(U_{K^f},U_K),\qquad
\pi_1(N)=W'.
$$
The contractible manifold~$\widetilde N$ is orientable.
The orientation character of the~$W$-action is trivial on~$W'=[W,W]$.
Hence~$N$ is orientable as well.

The assertion is immediate for the zero ring. Assume~$R\ne0$
and put~$A=R[W']$.
The boundary~$\partial\widetilde N=U_K$ is the universal cover
of~$Y$. Thus~\eqref{eq:pl-cover} gives
$$
H^i(W';A)\cong\tH_{m-i-1}(U_K;R).
$$
By Theorem~\ref{th:cover}~\eqref{th:cover-1}, the reduced homology
of~$U_K$ is concentrated in degree~$q-1$.
By Lemma~\ref{lem:enlarge} and
Proposition~\ref{lem:qp-first}~\eqref{lem:qp-first-2}, the least size
of a missing face of~$K$ with at least three vertices is~$q$.
Since~$H_{q-2}(U_K;\Z)=0$, Proposition~\ref{prop:qp-cubical} and
the universal coefficient theorem give a~$W'$-equivariant isomorphism
$$
\Pi_R\cong H_{q-1}(U_K;R).
$$

It follows that~$H^i(W';A)$ vanishes unless~$m-i-1=q-1$,
that is, unless~$i=m-q$. In degree~$m-q$ we obtain an isomorphism
of right~$A$-modules
$$
H^{m-q}(W';A)\cong\Pi_R,
$$
where~$c\cdot g=g^{-1}c$ for~$c\in\Pi_R$ and~$g\in W'$.
Moreover,~$\Pi_R$ is free of positive rank over~$R$.
Since~$N$ is a finite cubical complex with contractible universal
cover, it is a finite classifying space for~$W'$.
Thus~\eqref{eq:scalar-end} applies with~$r=m-q$.
The right and left actions of~$W'$ on~$\Pi_R$ have the same
endomorphisms. Hence~$\End_A(\Pi_R)=R\,\id$.
Since~$W'\le\Gamma$,
$$
R\,\id\ \subseteq\ \End_{R[\Gamma]}(\Pi_R)
\ \subseteq\ \End_A(\Pi_R)=R\,\id.
$$
Since~$\Pi_R$ is free of positive rank over~$R$, the scalar is unique.
This proves the asserted ring isomorphism. For~$R=\Z$, a nontrivial
direct sum decomposition would give a nontrivial idempotent in~$\Z$ by
projection onto a summand.
\end{proof}

\section{Betti numbers and group homology}\label{sec:qp-homology}

We prove Theorem~\ref{thm:main-bridge} without assuming~\cond{D} or~\cond{L}.
We first study the full subcomplexes that occur in the Betti number
formula for real toric manifolds over nestohedra.

\subsection{Homology of full subcomplexes}\label{subsec:full-homology}

For a building set~$\B$ on a finite set~$V$, write~$K_\B^{\odd}$
and~$K_\B^{\even}$ for the full subcomplexes of~$K_\B$ on the vertices
of odd and even cardinality, respectively.
The following proposition extends the reduction in~\cite{Choi-Yoon2026}
to arbitrary building sets.

\begin{proposition}\label{lem:remove}
Let~$\B$ be a building set on a finite set~$V$.
For each even subset~$I\subseteq V$, 
$$
(K_\B)_I\simeq K_{\B\vert_I}^{\odd}.
$$
\end{proposition}

\begin{proof}
If~$I=\varnothing$, both complexes are~$\{\varnothing\}$.
Otherwise, we delete the vertices~$A$ of~$(K_\B)_I$ with~$A\nsubseteq I$
in nondecreasing order of cardinality, breaking ties arbitrarily.
Let~$L$ be the complex just before deleting~$A$ and put~$J=A\cap I$.
Since the components of~$\B\vert_J$ partition~$J$ and~$|J|$ is odd,
some component~$A_0$ has odd cardinality.
It is still a vertex of~$L$, since~$A_0\subseteq I$.

We show that~$\Lk_L(A)$ is a cone with apex~$A_0$.
In~$\Lk_{K_\B}(A)$, the vertices properly contained in~$A$
form a join factor by~\eqref{eq:nested-link} applied within the component
containing~$A$ when~$A$ is properly contained in that component.
For disconnected~$\B$, the components retained as vertices in our
convention simply add cone points. If~$A$ is itself a component,
the vertices properly contained in~$A$ form a join factor because
nestedness can be checked separately in each component.

Since~$L$ is a full subcomplex, the join decomposition restricts
to~$\Lk_L(A)$. By the order of deletion, the remaining vertices
properly contained in~$A$ are exactly the elements of~$\B\vert_J$
of odd cardinality, including~$J$ itself if~$J\in\B$.
Each of these vertices lies in~$A_0$ or in a different component
of~$\B\vert_J$. No subset of~$J$ meeting two distinct components
belongs to~$\B$. Thus~$A_0$ can be added to any nested collection
of the remaining vertices properly contained in~$A$.
Hence~$\Lk_L(A)$ is a cone with apex~$A_0$.

Each deletion preserves the homotopy type by~\eqref{eq:Bar}.
The remaining vertices are the sets in~$\B\vert_I$ of odd cardinality.
Since~$|I|$ is even, these are exactly the vertices of~$K_{\B\vert_I}^{\odd}$,
including the odd components when~$\B\vert_I$ is disconnected.
A collection of these vertices is nested in~$\B$ if and only if
it is nested in~$\B\vert_I$.
\end{proof}

Suppose that~$\B$ is connected and~$|V|=s$ is even.
Since~$K_\B^{\odd}$ and~$K_\B^{\even}$ are full subcomplexes
on complementary vertex sets of the~$(s-2)$-sphere~$K_\B$,
Alexander duality gives
\begin{equation}\label{eq:alexander-duality}
\tH_i(K_\B^{\odd};k)\cong\tH^{s-i-3}(K_\B^{\even};k)
\end{equation}
over any field~$k$, where~$\tH^{-1}(\{\varnothing\};k)=k$.

\subsection{Proof of Theorem~\ref{thm:main-bridge}}\label{subsec:proof-bridge}

Let~$\B$ be a connected building set on~$V=[n+1]$.
For each field~$k$ with~$\Char k\ne2$ and each~$i>0$, the Betti number
formula~\cite{Choi-Park2017Cohomology,Choi-Yoon2026}
and Proposition~\ref{lem:remove} give
\begin{equation}\label{Betti_comp}
\beta_i(X_\B^\R;k)
=\sum_{\substack{\varnothing\ne I\subseteq V\\|I|\text{ even}}}
\dim_k\tH_{i-1}(K_{\B\vert_I}^{\odd};k).
\end{equation}

Fix~$3\le q\le n+1$ and put
$$
M:=X_{\B_q}^{\R},\qquad \Gamma:=\pi_1(M),\qquad
K:=K_{\B_q},\qquad S:=\B_q\setminus\{V\}.
$$
Put~$\Lambda:=\Lambda_{\B_q}$ and~$H:=\ker\Lambda$, and then~$M=\RZ_K/H$.

Let~$EH$ be a contractible free~$H$-CW complex with finitely many vertices.
Since~$K^f$ is flag and~$W_{K^f}=W_K$, it follows
from~\eqref{eq:qp-deck} and~\cite{Amelotte-Gorchakov2026} that
\begin{equation}\label{eq:borel-pair}
EH\times_H\RZ_{K^f}\simeq B\Gamma.
\end{equation}

For each even subset~$I\subseteq V$, put~$K_I=(K_{\B_q})_I$.
Since flagification commutes with restriction, the full subcomplex
of~$K^f$ on the vertices of~$K_I$ is~$(K_I)^f$.

Let~$k$ be a field with~$\Char k\ne2$.
Transfer for the covering
$EH\times\RZ_{K^f}\to EH\times_H\RZ_{K^f}$~\cite{Hatcher2002}
and the description of the~$H$-invariant summands~\cite{Choi-Park2020,Choi-Yoon2026}
give, for each~$i>0$,
\begin{equation}\label{eq:flag-summands}
H^i(\Gamma;k)\cong H^i(\RZ_{K^f};k)^H
\cong\bigoplus_{\substack{\varnothing\ne I\subseteq V\\|I|\text{ even}}}
\tH^{i-1}((K_I)^f;k).
\end{equation}

\begin{lemma}\label{lem:qp-homology}
For every field~$k$ with~$\Char k\ne2$,~$H_i(\Gamma;k)=0$ for all~$i>0$.
\end{lemma}

\begin{proof}
Let~$I$ be a nonempty even subset of~$V$.
We show that~$(K_I)^f$ is contractible.
Its singleton vertices form the simplex on~$\sigma_I$ since~$q\ge3$.
Delete the nonsingleton vertices in nondecreasing order of cardinality.
Just before deleting~$T$, choose~$x\in T\cap I$.
Every remaining nonsingleton neighbor~$B$ of~$T$ either contains~$T$
or is disjoint from~$T$ with~$B\cup T\notin\B_q$.
In the latter case,~$B\cup\{x\}\notin\B_q$, since otherwise
its union with~$T$ would belong to~$\B_q$.
Thus~$\{x\}$ is adjacent to~$T$ and to every other neighbor of~$T$.
Since the remaining complex is flag, the link of~$T$ is a cone
with apex~$\{x\}$. Each deletion preserves the homotopy type
by~\eqref{eq:Bar}, leaving the simplex on~$\sigma_I$.

Thus~\eqref{eq:flag-summands} gives~$H^i(\Gamma;k)=0$ for all~$i>0$.
The assertion follows by duality over~$k$.
\end{proof}

For the comparison over~$\Z_2$, recall the following notation.
\begin{itemize}
\item $d$ is the smallest size of a missing face of~$K$ with at least
three vertices.
\item $\MF_d(K)$ is the set of missing faces of~$K$ of size~$d$.
\item $m_d:=|\MF_d(K)|$.
\end{itemize}
By Proposition~\ref{prop:qp-cubical}, the first nonzero higher
homotopy group of~$M$ is~$\pi_{d-1}(M)$.
Put
$$
X:=EH\times_H\RZ_{K^f},\qquad
Y:=EH\times_H\RZ_K\subseteq X.
$$
By~\eqref{eq:borel-pair},~$X\simeq B\Gamma$.
Since~$H$ acts freely on~$\RZ_K$,~$Y\simeq M$.

We call the cells of~$X$ not contained in~$Y$ the \emph{relative cells}
of~$(X,Y)$. Every face of~$K^f$ outside~$K$ contains a missing face
of~$K$ with at least three vertices. Thus~$\RZ_K$ and~$\RZ_{K^f}$
have the same~$(d-1)$-skeleton, and there are no relative cells
of dimension less than~$d$. There are only finitely many relative
$d$-cells since~$EH$ has finitely many vertices and~$\RZ_{K^f}$ is
a finite cubical complex.

Note that~$H^*(M;\Z_2)$ is generated in degree one~\cite{Davis-Januszkiewicz1991}.

\begin{lemma}\label{lem:qp-small}
For each~$i$ with~$0\le i<d$, the equality
$\beta_i(\Gamma;\Z_2)=\beta_i(M;\Z_2)$ holds.
In degree~$d$,
$$
\beta_d(\Gamma;\Z_2)-\beta_d(M;\Z_2)
=\dim_{\Z_2}H_d(X,Y;\Z_2).
$$
\end{lemma}

\begin{proof}
We take homology and cohomology with coefficients in~$\Z_2$.
Since~$d\ge3$, the spaces~$X$ and~$Y$ have the same~$2$-skeleton.
Thus the inclusion~$c\colon Y\hookrightarrow X$ induces an isomorphism
in degree-one cohomology. Since~$Y\simeq M$, the ring~$H^*(Y)$
is generated in degree one. Hence~$c^*$ is surjective in every degree
and, by duality over~$\Z_2$,~$c_*$ is injective in every degree.

For~$i<d$, the map~$c_*$ is also surjective since~$H_i(X,Y)=0$.
In degree~$d$, the exact sequence of the pair therefore reduces to
$$
0\longrightarrow H_d(Y)\xrightarrow{c_*}H_d(X)
\longrightarrow H_d(X,Y)\longrightarrow0.
$$
Taking dimensions proves the lemma.
\end{proof}

\begin{lemma}\label{lem:relative-cubes}
The~$d$th relative Betti number is given by
$$
\dim_{\Z_2}H_d(X,Y;\Z_2)=m_d.
$$
\end{lemma}

\begin{proof}
The elements of~$K^f\setminus K$ of size~$d$ are precisely the
missing faces of~$K$ of size~$d$.
Thus every relative~$d$-cell is represented by~$v\times Q$,
where~$v$ is a vertex of~$EH$ and~$Q$ is a cube of~$\RZ_{K^f}$
whose varying coordinates are indexed by some~$\tau\in\MF_d(K)$.
Every such cell is a cycle.

Since sign changes preserve~$\tau$, sending this cell to the basis
vector~$e_\tau$ gives a well-defined map on relative~$d$-chains.
The relative~$(d+1)$-cells are represented by products of edges
with~$d$-cubes or of vertices with~$(d+1)$-cubes.
In the first case the two ends have the same image.
In the second case opposite faces either both lie in~$Y$ or have
the same image. Thus the map vanishes on boundaries and induces
a surjection
$$
H_d(X,Y;\Z_2)\longrightarrow (\Z_2)^{\MF_d(K)},
$$
since every~$\tau\in\MF_d(K)$ occurs.

To prove injectivity, we show that~$[v\times Q]$ depends only on~$\tau$.
The boundaries of~$e\times Q$ for edges~$e$ of~$EH$ show that the
class is independent of~$v$, since the~$1$-skeleton of~$EH$ is connected.
For each~$h\in H$, the cells~$v\times Q$ and~$hv\times hQ$ have the
same image in~$X$. Hence
$$
[v\times hQ]=[hv\times hQ]=[v\times Q].
$$
Since~$H=\ker\Lambda$, it suffices to find coordinates whose sign
changes preserve the class and whose columns of~$\Lambda$ span~$(\Z_2)^n$.
Together with~$H$, these sign changes generate all coordinate sign changes.

We argue by induction on the number of nonsingletons in~$\tau$.
Suppose that~$C\notin\tau$ and~$\tau\cup\{C\}\in K^f$.
Varying the~$C$-coordinate of~$Q$ gives a~$(d+1)$-cube with~$Q$
and its reflection in that coordinate as opposite faces.
If~$\tau$ is the only missing face in~$\tau\cup\{C\}$, all other
$d$-faces lie in~$\RZ_K$.
More generally, suppose that every other missing face of size~$d$
in~$\tau\cup\{C\}$ has fewer nonsingletons than~$\tau$.
Then the remaining relative faces cancel in opposite pairs by induction.
In either case the boundary relation shows that the sign change
in the~$C$-coordinate preserves the class.

Since~$d\ge3$, every pair of elements of~$\tau$ is compatible.
By minimality, only~$\tau$ itself can violate the second condition
for nestedness. Thus its elements are pairwise disjoint and their
union~$B$ belongs to~$\B_q$.

First let~$i\in B$. If~$\{i\}\in\tau$, the corresponding sign change
fixes~$Q$. Otherwise~$i$ lies in a nonsingleton~$T\in\tau$.
Then~$\tau\cup\{\{i\}\}$ is a clique, since~$\{i\}\cup T'\in\B_q$
for some~$T'\in\tau\setminus\{T\}$ would imply~$T\cup T'\in\B_q$.
Any missing face of size~$d$ in this clique other than~$\tau$
contains~$\{i\}$ and must omit~$T$ by disjointness.
It has one fewer nonsingleton. Thus changing the sign in
the~$\{i\}$-coordinate preserves the class.

If~$B=V$, the singleton columns already span~$(\Z_2)^n$.
Otherwise, choose a facet~$F$ of~$K$ containing the vertex~$B$.
For~$C\in F$ with~$C\nsubseteq B$, apply~\eqref{eq:nested-link} at~$B$.
Every proper subset of~$\tau$ is a face of~$K_{\B_q\vert_B}$,
while~$C$ corresponds to a vertex of~$K_{\B_q/B}$.
Hence~$\tau\cup\{C\}$ is a clique whose only missing face is~$\tau$,
and the sign change in the~$C$-coordinate preserves the class.
For~$C\in F$ with~$C\subseteq B$, its column is the sum of the
columns indexed by~$\{i\}$ for~$i\in C$.
Since the columns indexed by~$F$ form a basis of~$(\Z_2)^n$,
this completes the induction.
Thus~$[v\times Q]$ depends only on~$\tau$.
The resulting~$m_d$ classes span~$H_d(X,Y;\Z_2)$ and are linearly
independent since they map to distinct standard basis vectors.
\end{proof}

\begin{proof}[Proof of Theorem~\ref{thm:main-bridge}]
Lemmas~\ref{lem:qp-small} and~\ref{lem:relative-cubes}
give~\eqref{thm:main-bridge-1} over~$\Z_2$.
Extension of scalars gives the result for every field~$k$ with~$\Char k=2$.

Suppose now that~$\Char k\ne2$. By Lemma~\ref{lem:qp-homology},
we have~$\beta_i(\Gamma;k)=0$ for~$i>0$.
We apply~\eqref{Betti_comp} to~$\B_q$.
If~$\B_q\vert_I$ has a component of odd cardinality,
then~$K_{\B_q\vert_I}^{\odd}$ is a cone.
In particular, if every element of~$\B_q$ has odd cardinality,
then~$\beta_i(M;k)=0$ for all~$i>0$.

Otherwise, let~$\ell$ be the least even cardinality of an element
of~$\B_q$. Consider a nonempty even subset~$I\subseteq V$ for which
all components of~$\B_q\vert_I$ have even cardinality.
For each component~$C$, put~$\cG=\B_q\vert_C$ and~$s=|C|\ge\ell$.
If~$s=\ell$, every proper subset of~$C$ in~$\cG$ has odd cardinality.
Thus~$K_{\cG}^{\odd}=K_{\cG}$ is an~$(\ell-2)$-sphere.

Suppose that~$s>\ell$ and let~$F$ be a face of~$K_{\cG}^{\even}$.
The nested set~$F$ determines a partition of~$C$ into nonempty blocks,
one for each~$A\in F\cup\{C\}$~\cite{Postnikov2009}.
The block of~$A$ is obtained by removing from~$A$ the union of the
maximal elements of~$\{B\in F:B\subsetneq A\}$.
These are disjoint and have even cardinality, and then each block has even
cardinality. A minimal element of~$F\cup\{C\}$ is itself a block
of size at least~$\ell$. Hence~$s\ge\ell+2|F|$ and
$$
\dim K_{\cG}^{\even}\le\frac{s-\ell}{2}-1<s-\ell-1.
$$
By~\eqref{eq:alexander-duality},~$\tH_i(K_{\cG}^{\odd};k)=0$ for~$i\le\ell-2$.

If~$\B_q\vert_I$ has components~$C_1,\ldots,C_t$ with~$t\ge2$, then
$$
K_{\B_q\vert_I}^{\odd}
=K_{\B_q\vert_{C_1}}^{\odd}*\cdots*K_{\B_q\vert_{C_t}}^{\odd},
$$
since nestedness can be checked separately in each component.
The reduced homology of each factor vanishes below degree~$\ell-2$.
By the join formula, the first possible degree of nonzero reduced
homology is at least~$2(\ell-2)+1>\ell-2$.
Hence such an~$I$ contributes nothing to~\eqref{Betti_comp}
in degrees up to~$\ell-1$.
Thus~$\beta_i(M;k)=0$ for~$0<i<\ell-1$.
In degree~$\ell-1$, precisely the sets~$I\in\cQ_\ell$ contribute,
each with value one. Hence~$\beta_{\ell-1}(M;k)=|\cQ_\ell|$.
\end{proof}

\section{Permutation formulas for split graphs}\label{sec:permutations}

For fixed~$n$ and~$3\le q\le n$, the universal covers of~$M_q(G)$
have the same homotopy type for all connected split graphs~$G$
on~$[n+1]$, as we show below. The Betti numbers of~$M_q(G)$ can
still vary with~$G$. We study how these numbers depend on the
combinatorics of~$G$.

A building set~$\B$ on a finite ordered set~$V$ is \emph{chordal} if
$$
I\in\B,\quad |I|\ge2 \quad\Longrightarrow\quad I\setminus\{\min I\}\in\B.
$$
Thus every nonempty final segment of an increasingly ordered
set in~$\B$ belongs to~$\B$.

\subsection{Split graphs}\label{subsec:split}

For a graph~$G$ on~$V$ and~$I\subseteq V$, we have
$$
\B(G)\vert_I=\B(G\vert_I),\qquad
\B_q(G)\vert_I=\B_q(G\vert_I).
$$
The components of~$\B_q(G)\vert_I$ are the components of~$G\vert_I$
of size at least~$q$ and the singletons outside them.

A graph~$G$ is \emph{split} if its vertex set admits a partition
into a clique~$C$ and an independent set~$D$.
Fix such a partition~$V=C\sqcup D$ and an ordering of~$V$ in which
every vertex of~$D$ precedes every vertex of~$C$.
Each induced subgraph inherits both the partition and the order.

Let~$I\subseteq V$. Every component of~$G\vert_I$ with at least
two vertices meets~$C$. Since the vertices in~$C\cap I$ are
pairwise adjacent, there is at most one such component, and
it contains~$\max I$ whenever it exists.

For each vertex, all its neighbors with larger labels lie in~$C$
and hence form a clique. Thus~$\B(G)$ is chordal~\cite{Postnikov-Reiner-Williams2008}
and satisfies~\cond{D}.
If~$G$ is connected, then~$\B(G)$ also satisfies~\cond{L}
for~$3\le q\le |V|$~\cite{Deshpande-Roy-Singh-Van_Tuyl2024},
since the complement of a split graph is chordal.

Suppose that~$G$ is connected and~$3\le q<|V|$. By~\cond{D}
there is a connected induced subgraph on~$q+1$ vertices.
Deleting either of two distinct leaves of a spanning tree gives
two distinct elements of~$\cQ_q$. By Theorem~\ref{th:cover}~\eqref{th:cover-1},
the universal cover of~$M_q(G)$ is therefore homotopy equivalent
to a countably infinite wedge of~$(q-1)$-spheres.
To see how the Betti numbers can vary, take~$q=3$.
The complete graph~$K_5$ and the star~$K_{1,4}$ have
five and four connected induced subgraphs on four vertices, respectively.
Thus Theorem~\ref{thm:main-bridge}~\eqref{thm:main-bridge-2}
gives~$\beta_3(M_3(K_5))=5$ and~$\beta_3(M_3(K_{1,4}))=4$.

\subsection{Proof of Theorem~\ref{thm:main-toric}}\label{subsec:proof-h}

For a connected building set~$\B$ on~$[n+1]$, write
$h_{P_\B}(t)=\sum_{i=0}^n h_i(P_\B)t^i$ for the~$h$-polynomial of~$P_\B$.

For a permutation~$w=w_1\cdots w_{n+1}$ of~$[n+1]$,
put~$V_i(w)=\{w_1,\ldots,w_i\}$.
Recall that~$w\in\fS(\B)$ if and only if~$w_i$ and~$\max V_i(w)$
lie in the same component of~$\B\vert_{V_i(w)}$ for every~$1\le i\le n+1$.

A~\emph{$\B$-tree} is a rooted tree on~$[n+1]$ with the following properties.
The set of descendants of each vertex, including the vertex itself,
belongs to~$\B$. The union of the descendant sets of any two or more
pairwise incomparable vertices lies outside~$\B$~\cite{Postnikov2009}.

The map~$\Psi_\B$ from permutations to~$\B$-trees
restricts to a bijection from~$\fS(\B)$ to the set of~$\B$-trees
by~\cite{Postnikov-Reiner-Williams2008}.
The components of the forest induced by~$V_i(w)$ in~$\Psi_\B(w)$
have the same vertex sets as the components of~$\B\vert_{V_i(w)}$.
Each is rooted at its last vertex in~$w$.

Let~$\des(T)$ denote the number of edges of~$T$
whose child has a larger label than its parent.
By~\cite{Postnikov-Reiner-Williams2008},
\begin{equation}\label{eq:tree-count}
h_i(P_\B)
=
\#\{T:T\text{ is a }\B\text{-tree and }\des(T)=i\}.
\end{equation}

Let~$G$ be a connected split graph on~$[n+1]=C\sqcup D$ with~$d<c$ for all~$d\in D$ and~$c\in C$.
Put~$\B=\B(G)$ and fix~$2\le q\le n+1$.
For~$q=2$, the bijection preserves the number of descents
by~\cite{Postnikov-Reiner-Williams2008}, since~$\B$ is chordal.
For~$q\ge3$, a word~$w\in\fS(\B_q)$ and its tree~$\Psi_{\B_q}(w)$
may have different numbers of descents. We will rearrange an initial
segment of~$w$ to obtain a word in~$\fS^{(q)}(\B)$ with
exactly~$\des(\Psi_{\B_q}(w))$ descents.

For a permutation~$w$ of~$[n+1]$, let~$p_q(w)$ be the first
index~$i$ for which~$G\vert_{V_i(w)}$ has a component of size at least~$q$.
Write~$I_q(w)$ for the vertex set of this component.
Both~$p_q(w)$ and~$|I_q(w)|$ may exceed~$q$.

\begin{lemma}\label{lem:tree-descents}
Let~$w\in\fS(\B_q)$ and put~$p=p_q(w)$ and~$I=I_q(w)$. Then
$$
\des(\Psi_{\B_q}(w))=\des(w_p\cdots w_{n+1})
+\bigl|\{v\in I:v>w_p\}\bigr|.
$$
\end{lemma}

\begin{proof}
Write~$V_i=V_i(w)$.
For~$i<p$, the restriction~$\B_q\vert_{V_i}$ consists of singletons.
For~$i\ge p$, let~$J_i$ be the vertex set of the unique component
of~$G\vert_{V_i}$ of size at least~$q$. In particular,~$J_p=I$.
The components of~$\B_q\vert_{V_i}$ have vertex sets~$J_i$ and~$\{v\}$
for~$v\in V_i\setminus J_i$.
The chosen labeling and~$C\cap V_i\subseteq J_i$ imply~$\max V_i\in J_i$.
The~$\B_q$-permutation condition gives
$$
w_1<\cdots<w_{p-1},
\qquad
w_i\in J_i\quad\text{for all }p\le i\le n+1.
$$

In the forest induced by~$V_i$ in~$\Psi_{\B_q}(w)$, the component on~$J_i$
is rooted at~$w_i$ for~$i\ge p$.
At~$i=p$, all vertices of~$I\setminus\{w_p\}$ become children of~$w_p$,
and the vertices of~$V_p\setminus I$ remain isolated.
At each subsequent step,~$J_{i-1}\subseteq J_i$. Since~$w_i$ is
the only new vertex, the old root~$w_{i-1}$ becomes a child of~$w_i$.
Thus the nonleaves form the path~$w_p,\ldots,w_{n+1}$ to the root.

Any other child~$v$ of~$w_i$, where~$i>p$, was isolated in~$G\vert_{V_{i-1}}$.
Since~$J_{i-1}$ intersects~$C$, such a vertex~$v$ belongs to~$D$.
The only possible neighbor of~$v$ in~$J_i$ is~$w_i$.
Thus~$w_i\in C$ and~$v<w_i$.
Consequently, only the edges on this path and the edges from~$w_p$
to its larger children can contribute descents.
The path contributes~$\des(w_p\cdots w_{n+1})$, and the larger children
are precisely the vertices~$v\in I$ with~$v>w_p$.
\end{proof}

\begin{proof}[Proof of Theorem~\ref{thm:main-toric}]
Fix~$w\in\fS(\B_q)$ and put~$V_i=V_i(w)$,~$p=p_q(w)$ and~$I=I_q(w)$.
Recall that~$w_1<\cdots<w_{p-1}$, since~$\B_q\vert_{V_{p-1}}$
consists of singletons.
Define~$\Phi(w)$ by moving the elements of~$I$ larger than~$w_p$
to the positions immediately before~$w_p$ in decreasing order,
leaving all other entries in their original relative order.
Only the first~$p-1$ entries are rearranged.
As no component of~$G\vert_{V_{p-1}}$ has size at least~$q$,
we have~$p_q(\Phi(w))=p$ and~$I_q(\Phi(w))=I$.

We claim that~$\Phi\colon\fS(\B_q)\to\fS^{(q)}(\B)$ is a bijection.
Write~$I=\{a_1<\cdots<a_s\}$ and~$w_p=a_j$.
In~$\Phi(w)$, the block~$a_s,a_{s-1},\ldots,a_j$ ends at position~$p$.
Since~$a_s=\max V_p$, the prefix ending at~$a_s$ is increasing.
For~$j\le i<s$, the vertices~$a_i,\ldots,a_s$ induce a connected
subgraph, since~$I\in\B$ and~$\B$ is chordal.
Thus each~$a_i$ lies in the component of~$a_s$ when it appears.
After the first~$p$ entries the prefix sets are unchanged, and
the~$\B_q$-permutation condition implies the~$\B$-permutation condition
since~$\B_q\subseteq\B$. As the subword on~$I$ has the required form,
we obtain~$\Phi(w)\in\fS^{(q)}(\B)$.

Conversely, let~$x\in\fS^{(q)}(\B)$ and put~$p=p_q(x)$
and~$I=I_q(x)=\{a_1<\cdots<a_s\}$.
Since the component~$I$ first appears at step~$p$, we have~$x_p\in I$.
Write~$x_p=a_j$. The subword of~$x$ on~$I$ is~$(a_1,\ldots,a_{j-1},a_s,\ldots,a_j)$.
Each vertex of~$V_p(x)\setminus I$ is isolated in~$G\vert_{V_p(x)}$.
It must be the largest entry of its prefix when it appears and
therefore precedes~$a_s=\max V_p(x)$.
Each entry of~$I$ up to and including~$a_s$
is larger than all preceding entries of~$I$. It is also larger than
all preceding entries outside~$I$, since otherwise the prefix maximum
would be isolated, contrary to the~$\B$-permutation condition.
Thus the entire prefix ending at~$a_s$ is increasing.

Let~$w$ be the permutation obtained from~$x$ by arranging its first~$p-1$
entries in increasing order. Then~$p_q(w)=p$ and~$I_q(w)=I$.
The~$\B_q$-permutation condition holds before step~$p$ since
the first~$p-1$ entries are increasing.
For~$i\ge p$, we have~$V_i(w)=V_i(x)$ and~$w_i=x_i$.
By the labeling, the component of~$\max V_i(x)$
in~$G\vert_{V_i(x)}$ contains~$I$.
Since~$x\in\fS(\B)$, this component also contains~$x_i$.
Its size is at least~$q$, making it a component of~$\B_q\vert_{V_i(w)}$.
Thus~$w\in\fS(\B_q)$.
Since every vertex of~$V_p(x)\setminus I$ precedes~$a_s$ in~$x$,
the entries~$a_s,\ldots,a_j$ form a block ending at position~$p$.
The entries before~$a_s$ are increasing, and then~$\Phi(w)=x$.
Conversely, sorting the first~$p-1$ entries of~$\Phi(w)$ recovers~$w$,
since~$w_1<\cdots<w_{p-1}$.
Thus~$\Phi$ is a bijection.

The first~$p$ entries of~$\Phi(w)$ have exactly~$s-j$ descents,
and the entry at position~$p$ is still~$w_p$. Since~$s-j$ is the number
of elements of~$I$ larger than~$w_p$, Lemma~\ref{lem:tree-descents} gives
$$
\des(\Phi(w))=(s-j)+\des(w_p\cdots w_{n+1})=\des(\Psi_{\B_q}(w)).
$$
By~\eqref{eq:tree-count} and the two bijections, we obtain
\begin{equation*}
h_{P_{\B_q}}(t)=\sum_{w\in\fS(\B_q)}t^{\des(\Psi_{\B_q}(w))}
=\sum_{x\in\fS^{(q)}(\B)}t^{\des(x)}.
\qedhere
\end{equation*}
\end{proof}

\begin{example}\label{ex:q-standard-h}
Take~$q=4$ and~$w=(2,3,4,5,1,6)$ for the split graph~$G$ below.
Circles and squares indicate~$C$ and~$D$, respectively.
The thick edges of~$\Psi_{\B_4}(w)$ are descents.
\begin{center}
\begin{tikzpicture}[
  vertex/.style={circle,draw,fill=white,minimum size=6mm,inner sep=0pt},
  line width=0.5pt,
  font=\small
]
\node[vertex] (v4) at (1.5,5) {$4$};
\node[vertex] (v5) at (3,3) {$5$};
\node[vertex] (v6) at (4.5,5) {$6$};
\draw (v4) -- (v5);
\draw (v5) -- (v6);
\draw (v4) -- (v6);
\node[vertex, rectangle] (v1) at (3,4) {$1$};
\node[vertex, rectangle] (v2) at (1,3) {$2$};
\node[vertex, rectangle] (v3) at (4.5,3) {$3$};
\draw (v4) -- (v1);
\draw (v4) -- (v2);
\draw (v5) -- (v2);
\draw (v6) -- (v3);
\node at (2.75,2.4) {$G$};
\node[vertex] (t6) at (8.35,5.45) {$6$};
\node[vertex, rectangle] (t1) at (7.7,4.3) {$1$};
\node[vertex, rectangle] (t3) at (9.6,4.3) {$3$};
\node[vertex, rectangle] (t2) at (6.45,3) {$2$};
\node[vertex] (t4) at (7.7,3) {$4$};
\node[vertex] (t5) at (8.95,3) {$5$};
\draw (t6)--(t1) (t6)--(t3);
\draw[line width=1.35pt] (t1)--(t2) (t1)--(t4) (t1)--(t5);
\node at (8,2.4) {$\Psi_{\B_4}(w)$};
\end{tikzpicture}
\end{center}
The prefix~$2345$ induces the components~$\{2,4,5\}$ and~$\{3\}$.
Adding~$1$ gives~$p_4(w)=5$ and~$I_4(w)=\{1,2,4,5\}$.
The three children of~$1$ give the three descents of~$\Psi_{\B_4}(w)$,
whereas~$w$ has only one descent.
Moving~$5,4,2$ immediately before~$w_5=1$ gives
the permutation~$\Phi(w)=(3,5,4,2,1,6)$ with three descents.
This word belongs to~$\fS^{(4)}(\B)$. It does not belong to~$\fS(\B_4)$,
since the prefix~$354$ has last entry~$4$ and largest entry~$5$,
in distinct components of~$\B_4\vert_{\{3,4,5\}}$.
Counting descents in~$\fS^{(4)}(\B)$ gives
$$
h_{P_{\B_4}}(t)=1+13t+21t^2+21t^3+13t^4+t^5.
$$
\end{example}

For the complete graph,~$\Phi$ agrees with the bijection
in~\cite{Gaiffi-Interdonato2026} for~$k=n+1-q$ in the notation
of~\cite{Lin2024}, upon identifying~$w$ with~$(V_{q-1}(w),w_q\cdots w_{n+1})$.

For~$q=2$, the bijection~$\Phi$ gives~$|\fS^{(2)}(\B)|=|\fS(\B)|$. Since~$\fS^{(2)}(\B)\subseteq\fS(\B)$,
the two sets coincide.

\subsection{Proof of Theorem~\ref{thm:main-real}}\label{subsec:proof-betti}

Write~$\widetilde\beta_i$ for the~$i$th reduced Betti number over~$\Q$.
Let~$G$ be a connected split graph on~$[n+1]=C\sqcup D$
with~$d<c$ for~$d\in D$ and~$c\in C$.
Put~$\B=\B(G)$ and fix~$2\le q\le n+1$.
For~$i\ge1$, we apply~\eqref{Betti_comp} to~$\B_q$ over~$\Q$.
Since~$\B_q\vert_I=\B_q(G\vert_I)$, the summand indexed by~$I$
is~$\widetilde\beta_{i-1}(K_{\B_q(G\vert_I)}^{\odd})$.
If~$|I|<q$, the restriction consists of singletons.
If~$G\vert_I$ is disconnected, at least one component lies entirely
in~$D$ and hence consists of a single vertex.
In either case the odd subcomplex is a cone with apex given by
a singleton component of~$\B_q(G\vert_I)$.

It remains to compute~$\widetilde\beta_{i-1}(K_{\B_q(G\vert_I)}^{\odd})$
when~$G\vert_I$ is connected and~$|I|=2k\ge q$.

The \emph{order complex}~$\Delta(\cP)$ of a poset~$\cP$ consists
of its chains. A simplicial complex is \emph{pure} if its facets
have the same dimension. A pure~$d$-dimensional complex is
\emph{shellable} if its facets admit an ordering in which each facet
after the first meets the union of the preceding facets in a
pure~$(d-1)$-dimensional subcomplex.
The reduced homology of a pure shellable complex vanishes
below its top dimension~\cite{Wachs2007}.

For a bounded graded poset, selecting a set~$R$ of interior
ranks means retaining only the elements whose ranks lie in~$R$.
If the poset is EL-shellable, the order complex of this subposet
is pure and shellable of dimension~$|R|-1$~\cite{Bjorner-Wachs1983}.

\begin{lemma}\label{lem:q-odd-betti}
Let~$G$ be a connected split graph on~$V=C\sqcup D$ with~$|V|=2k$,
where every vertex of~$D$ is smaller than every vertex of~$C$.
Put~$\B=\B(G)$. For~$2\le q\le 2k$ and~$r=\lceil q/2\rceil$, we have
$$
\widetilde\beta_i(K_{\B_q}^{\odd})
=
\begin{cases}
|\Alt_r(\B)|,&i=k+r-2,\\
0,&i\neq k+r-2.
\end{cases}
$$
\end{lemma}

\begin{proof}
Recall that a permutation in~$\Alt_r(\B)$ decreases through
position~$2r$ and, if~$r<k$, then alternates starting with an ascent.
First suppose that~$k=r$. Then~$q=2k-1$ or~$2k$.
Since every proper subset of~$V$ in~$\B_q$ has odd cardinality,~$K_{\B_q}^{\odd}=K_{\B_q}$ is a sphere of dimension~$2k-2=k+r-2$.
The decreasing word is the unique element of~$\Alt_k(\B)$,
since every prefix is connected by chordality.

Suppose now that~$k>r$. Consider the inclusion poset
$$
\cP_{\B_q}=\{J\in\B_q:J\subsetneq V,\ |J|\text{ is even}\}.
$$
The union of any two even sets in~$\B_q$ induces a connected graph
since both sets meet the clique~$C$. Thus they can occur together
in a nested set only if they are comparable.
Conversely, every chain in~$\cP_{\B_q}$ is nested.
Hence~$K_{\B_q}^{\even}=\Delta(\cP_{\B_q})$.
By~\eqref{eq:alexander-duality}, we have
\begin{equation}\label{eq:Alx_Uni}
\widetilde\beta_i(K_{\B_q}^{\odd})
=\widetilde\beta_{2k-3-i}\bigl(\Delta(\cP_{\B_q})\bigr).
\end{equation}

Put~$\widehat{\cP}_\B=\cP_{\B_2}\cup\{\varnothing,V\}$.
Every induced subgraph of~$G$ has at most one nonsingleton component.
Hence~$J\in\widehat{\cP}_\B$ if and only if all components
of~$G\vert_J$ have even cardinality.
Since~$\B$ is chordal,~$\widehat{\cP}_\B$ is EL-shellable
with rank function~$J\mapsto |J|/2$~\cite{Choi-Yoon2026}.
Put~$R=\{r,\ldots,k-1\}$. The condition~$|J|\ge q$ is equivalent
to~$|J|/2\ge r$ for even~$|J|$. Thus~$\cP_{\B_q}$ is obtained
by selecting the ranks in~$R$ from~$\widehat{\cP}_\B$.
Its order complex is pure and shellable of dimension~$k-r-1$.
Hence its reduced homology is concentrated in degree~$k-r-1$.
By~\eqref{eq:Alx_Uni}, the only possible degree for the reduced
homology of~$K_{\B_q}^{\odd}$ is~$i=2k-3-(k-r-1)=k+r-2$.

To compute the Betti number in this degree, we express the reduced Euler
characteristic of~$\Delta(\cP_{\B_q})$ in terms of~$\B$-permutations.
For~$T=\{t_1<\cdots<t_s\}\subseteq R$, put
$$
\cF_T
=
\bigl\{J_1\subsetneq\cdots\subsetneq J_s \mid
J_i\in\cP_{\B_q},\ |J_i|=2t_i\bigr\}.
$$
Set~$t_0=0$ and~$t_{s+1}=k$.
For~$T=\varnothing$, let~$\cF_{\varnothing}$ consist of the empty chain.
Let~$\cW_T$ consist of the~$\B$-permutations~$x_1\cdots x_{2k}$ satisfying
$$
x_{2t_{i-1}+1}>\cdots>x_{2t_i}
\qquad\text{for each } 1\leq i\leq s+1.
$$

Given~$(J_1,\ldots,J_s)\in \cF_T$, put~$J_0=\varnothing$
and~$J_{s+1}=V$. We list the elements of each~$J_i\setminus J_{i-1}$
in decreasing order and concatenate the lists to obtain~$x=x_1\cdots x_{2k}$.
Each~$G\vert_{J_i}$ with~$i\ge1$ is connected since~$J_i\in\B$.
In particular,~$x_1\in C$. Every later vertex in~$C$ is adjacent
to~$x_1$, while a vertex in~$D\cap(J_i\setminus J_{i-1})$ has a
neighbor in~$C\cap J_i$. This neighbor precedes the vertex,
either in an earlier block or within the same decreasing block.
Thus each prefix induces a connected subgraph and~$x\in\cW_T$.

Conversely, let~$x\in\cW_T$. Since~$x_1>x_2$, the~$\B$-permutation
condition implies that~$\{x_1,x_2\}$ is an edge. In particular,~$x_1\in C$.
Since every vertex of~$D$ is smaller than every vertex of~$C$,
the maximum of each nonempty prefix lies in~$C$.
Each vertex of~$D$ lies in the component of the prefix maximum
when it appears. As~$C$ is a clique, every prefix induces a connected subgraph.
As~$2t_i\ge q$, the sets~$J_i=V_{2t_i}(x)$,~$1\le i\le s$, form a chain
in~$\cF_T$. This construction inverts the preceding one because
the prescribed blocks of~$x$ are decreasing.

Each chain in~$\cF_T$ gives a simplex of dimension~$|T|-1$,
including the empty simplex when~$T=\varnothing$.
Since the reduced homology is concentrated in dimension~$|R|-1$,
the reduced Euler characteristic gives
$$
\widetilde\beta_{|R|-1}\bigl(\Delta(\cP_{\B_q})\bigr)
=\sum_{T\subseteq R}(-1)^{|R|-|T|}|\cF_T|
=\sum_{T\subseteq R}(-1)^{|R|-|T|}|\cW_T|.
$$
For~$x\in\cW_R$, put~$A(x)=\{i\in R:x_{2i}<x_{2i+1}\}$.
The prescribed blocks are decreasing precisely when every ascent
occurs at a block boundary. Thus~$x\in\cW_T$ if and only
if~$A(x)\subseteq T$. Its contribution to the last sum is
$$
\sum_{A(x)\subseteq T\subseteq R}(-1)^{|R|-|T|}
=\begin{cases}
1,&A(x)=R,\\
0,&A(x)\ne R.
\end{cases}
$$
The words with~$A(x)=R$ are exactly the elements of~$\Alt_r(\B)$.
The result follows from~\eqref{eq:Alx_Uni}.
\end{proof}

\begin{proof}[Proof of Theorem~\ref{thm:main-real}]
Put~$r=\lceil q/2\rceil$. For~$i\ge1$, only connected vertex
sets~$I$ of even cardinality~$2k\ge q$ can contribute
to~\eqref{Betti_comp}. By Lemma~\ref{lem:q-odd-betti} applied
to~$G\vert_I$, the corresponding summand vanishes unless
$$
i-1=k+r-2,\qquad\text{or equivalently,}\qquad |I|=2i-2r+2.
$$
In this degree it equals~$|\Alt_r(\B\vert_I)|$.
Substituting into~\eqref{Betti_comp} proves the theorem.
\end{proof}

\begin{example}
Consider again the graph in Example~\ref{ex:q-standard-h}
with~$q=4$ and~$r=2$. Each of the eight connected four-vertex
sets contributes its decreasing word in degree~$3$.
Appending the remaining two vertices in decreasing order gives
the eight~$\B$-permutations with decreasing blocks of lengths~$4$ and~$2$.
Only~$654321$ has no ascent at position~$4$.
Hence~$|\Alt_2(\B)|=7$. Together with Example~\ref{ex:q-standard-h},
this gives
$$
\begin{array}{c|rrrrrr}
i&0&1&2&3&4&5\\ \hline
\beta_i(M_4(G);\Z_2)&1&13&21&21&13&1\\
\beta_i(M_4(G);\Q)&1&0&0&8&7&0
\end{array}
$$
\end{example}

\noindent\textbf{Acknowledgment.}
The author benefited from discussions with ChatGPT~(OpenAI) in the course of this research.
The author takes full responsibility for the content of this paper.

\bibliographystyle{amsplain}

\end{document}